\documentclass[11pt]{article}
\usepackage[margin=1in]{geometry}
\usepackage{amsmath,amssymb,amsthm}
\usepackage{booktabs}
\usepackage[hidelinks]{hyperref}

\newtheorem{theorem}{Theorem}[section]
\newtheorem{lemma}[theorem]{Lemma}
\newtheorem{proposition}[theorem]{Proposition}
\newtheorem{conjecture}[theorem]{Conjecture}
\theoremstyle{definition}
\newtheorem{definition}[theorem]{Definition}
\newtheorem{example}[theorem]{Example}

\newcommand{\Z}{\mathbb{Z}}
\newcommand{\F}{\mathbb{F}}
\newcommand{\BP}{\mathrm{BP}}

\title{Efficient Baranyai Partitions via Orbit Lifting}
\author{Yeow Meng Chee\\[2pt]
\small Singapore University of Technology and Design\\
\small \texttt{ymchee@sutd.edu.sg}
\and
Tuvi Etzion\\[2pt]
\small Technion -- Israel Institute of Technology\\
\small \texttt{etzion@cs.technion.ac.il}}
\date{}

\begin{document}
\maketitle

\begin{abstract}
We resolve the problem left open by Chee et al.\ in 2021 by giving an efficient construction of Baranyai partitions for block size four and every admissible order. Our method, which we call orbit lifting, also yields the first efficient constructions for block sizes five and seven. In addition, it gives a new efficient construction for block size three. The method combines translation orbits with linear algebra over finite fields. It does not require recursion or auxiliary designs. The resulting partitions can be generated in time linear in their size, and each parallel class can be produced independently in $O(n)$ time.
\end{abstract}

\section{Introduction}

A \emph{parallel class} of $k$-subsets of a finite set $V$ is a set of pairwise disjoint $k$-subsets whose union is $V$. Baranyai \cite{Baranyai1975} proved the following theorem.

\begin{theorem}[Baranyai \cite{Baranyai1975}]\label{thm:baranyai}
If $k$ divides $n$, then the $k$-subsets of an $n$-set can be partitioned into $\binom{n-1}{k-1}$ parallel classes.
\end{theorem}

Such a partition is a \emph{Baranyai partition}. It is also known as a parallelism of the complete design \cite{Cameron1976} and as a one-factorization of the complete $k$-uniform hypergraph. For $k=2$, it is a one-factorization of the complete graph \cite{Wallis1997}.

Baranyai's proof proceeds by induction on the number of points and uses the integrality of network flows at each step. Brouwer and Schrijver \cite{BrouwerSchrijver1979}, as well as van Lint and Wilson \cite{vanLintWilson2001}, give other accounts of the proof. The proof yields an algorithm whose running time is polynomial in $n$. However, this running time is much larger than the number $\binom{n}{k}$ of $k$-subsets. Chee et al.\ \cite{CheeEtAl2021} call a construction \emph{efficient} if it produces the whole partition in time linear in $\binom{n}{k}$ and produces any single parallel class in $O(n)$ time.

For $k=2$, the round-robin schedule \cite{Wallis1997} is an efficient construction. For $k=3$, Peltesohn \cite{Peltesohn1936} proved Theorem~\ref{thm:baranyai} by efficient constructions. For $k=4$, Chee et al.\ \cite{CheeEtAl2021} gave recursive constructions that take Baranyai partitions of smaller orders for $k=3$ and $k=4$ as input. They cover $n=4t$ with $t\equiv 0,3,4,6,8,9\pmod{12}$. The remaining residues $t\equiv 1,2,5,7,10,11\pmod{12}$ were announced for a sequel, which did not appear. Thus an efficient construction for every $n$ divisible by $4$ has remained open since 2021. Our main result answers this question.

\begin{theorem}\label{thm:main}
Let $k\in\{3,4,5,7\}$ and let $m$ be a positive integer. There is an explicit partition of the $k$-subsets of $\Z_m\times\F_k$ into parallel classes. It can be listed in $O\big(\binom{km}{k}\big)$ time, and each of its parallel classes can be produced on its own in $O(m)$ time.
\end{theorem}

For $k=4$, Theorem~\ref{thm:main} gives an efficient Baranyai partition of the $4$-subsets of an $n$-set for every $n$ divisible by $4$. A single construction gives all these partitions, and it does not use recursion or auxiliary designs. For $k=3$, Theorem~\ref{thm:main} gives an efficient construction that differs from that of Peltesohn. For $k=5$ and $k=7$, it gives the first efficient constructions. Table~\ref{tab:compare} compares these results with the previously known ones.

\begin{table}[ht]
\centering
\caption{Orders $n$ for which efficient constructions are known, for block size $k$.}\label{tab:compare}
\begin{tabular}{lll}
\toprule
$k$ & Previously known & This paper\\
\midrule
$3$ & all $n\equiv0\pmod 3$ \cite{Peltesohn1936} & all $n\equiv0\pmod 3$, by a new construction\\
$4$ & $n=4t$ with $t\equiv0,3,4,6,8,9\pmod{12}$ \cite{CheeEtAl2021} & all $n\equiv0\pmod 4$\\
$5$ & none & all $n\equiv0\pmod 5$\\
$7$ & none & all $n\equiv0\pmod 7$\\
\bottomrule
\end{tabular}
\end{table}

The group $\Z_m$ acts on $\Z_m\times\F_k$ by translating the first coordinate. Our method, which we call \emph{orbit lifting}, groups the $k$-subsets according to the translation orbits of their projections onto $\Z_m$. It then resolves each group into parallel classes independently. In a parallel class of one group, every point of $\Z_m$ distributes its $k$ copies among the $k$-subsets whose projections contain it. We make these choices by linear maps over finite fields. Then the requirement that every $k$-subset of the group is used exactly once becomes the requirement that certain vectors form a basis. For prime $k$, the problem separates into two parts. The first is a linear-algebraic problem on $\Z_m$, which a single greedy lemma solves for every $m$. The second is a finite combinatorial problem on $\F_k$. It asks for a choice of translation classes of subsets of $\F_k$, and it does not depend on $m$. Once the finite problem is solved for one prime $k$, the construction gives a Baranyai partition for every $m$. For $k=7$, some combinations of translation classes cannot occur together in a partition of $\F_7$. The finite problem can be solved nevertheless.

\section{Orbit Lifting}

Throughout, $k\in\{3,4,5,7\}$, $m$ is a positive integer, and $V=\Z_m\times\F_k$. For vectors $u$ and $v$ over a field, we write $u\cdot v$ for their standard inner product. This section sets up orbit lifting. It reduces Theorem~\ref{thm:main} to one translation orbit at a time, and it collects the tools used for every $k$.

\subsection{Lifting Families}

For $x\in\Z_m$, the set $\{x\}\times\F_k$ is the \emph{fiber} over $x$. A \emph{block} is a $k$-subset of $V$.

\begin{definition}
A \emph{Baranyai partition} $\BP(n,k)$ is a partition of the $k$-subsets of an $n$-set into parallel classes.
\end{definition}

\begin{definition}
The \emph{projection} $\sigma(Q)$ of a block $Q$ is the multiset of first coordinates of the elements of $Q$.
\end{definition}

\begin{definition}
The \emph{shape} of a multiset of size $k$ is the partition of $k$ formed by the multiplicities of its elements.
\end{definition}

\begin{definition}
A \emph{lift} of a multiset $M$ of size $k$ with elements in $\Z_m$ is a block $Q$ with $\sigma(Q)=M$.
\end{definition}

Let $x$ have multiplicity $\mu_x$ in $M$. A lift of $M$ consists of a $\mu_x$-subset of the fiber over $x$, for every $x$. Hence $M$ has $\prod_x\binom{k}{\mu_x}$ lifts. The group $\Z_m$ acts on $V$ by $(x,g)+i=(x+i,g)$ and on multisets by translating every element. This action commutes with projection and preserves shape.

\begin{definition}
Let $\mathcal{O}$ be a $\Z_m$-orbit of multisets of size $k$ with elements in $\Z_m$. A \emph{lifting family} for $\mathcal{O}$ is a set of parallel classes of $V$ with the following properties. Every block in these classes has its projection in $\mathcal{O}$. Every block with projection in $\mathcal{O}$ lies in exactly one of these classes.
\end{definition}

\begin{example}\label{ex:run}
Let $k=4$ and $m=3$, so that $V$ has $12$ points. The multiset $\{0,0,0,1\}$ has shape $(3,1)$. It has $\binom43\binom41=16$ lifts, and one of them is $\{(0,0),(0,1),(0,\omega),(1,\omega^2)\}$. Its orbit consists of $\{0,0,0,1\}$, $\{1,1,1,2\}$, and $\{2,2,2,0\}$. There are five orbits. They are represented by $\{0,0,0,0\}$, $\{0,0,0,1\}$, $\{0,0,0,2\}$, $\{0,0,1,1\}$, and $\{0,0,1,2\}$, and their multisets have $1$, $16$, $16$, $36$, and $96$ lifts, respectively. Each orbit has $3$ multisets, and every parallel class contains $3$ blocks. Hence a lifting family for an orbit whose multisets have $L$ lifts consists of $L$ classes. The five lifting families constructed below therefore give $1+16+16+36+96=165$ classes. This is the number $\binom{11}{3}$ of classes of a $\BP(12,4)$.
\end{example}

\begin{lemma}\label{lem:union}
If $\mathcal{L}_{\mathcal{O}}$ is a lifting family for every orbit $\mathcal{O}$, then $\bigcup_{\mathcal{O}}\mathcal{L}_{\mathcal{O}}$ is a $\BP(km,k)$ on $V$.
\end{lemma}

\begin{proof}
Let $\mathcal{O}$ be the orbit of the projection of a block. The block lies in exactly one class of $\mathcal{L}_{\mathcal{O}}$. It does not lie in any class of $\mathcal{L}_{\mathcal{O}'}$ for $\mathcal{O}'\ne\mathcal{O}$.
\end{proof}

Two orbits are treated in the same way for every $k$. The first is the orbit of $\{0,\dots,0\}$. It consists of the projections of the fibers, and each of its multisets has a single lift, namely the fiber itself. Hence the \emph{class of fibers}, which consists of all fibers, is a lifting family for this orbit. The second is the orbit of a coset of the subgroup of order $k$.

\begin{proposition}\label{prop:cosets}
Let $m=kr$, and let $B=x_0+\{0,r,2r,\dots,(k-1)r\}$. For $v=(v_1,\dots,v_{k-1})\in\F_k^{k-1}$, put $v_0=0$ and
\[
\mathcal{C}_v=\Big\{\big\{(x_0+x+jr,\ g+v_j) : 0\le j<k\big\} : 0\le x<r,\ g\in\F_k\Big\}.
\]
Then $\{\mathcal{C}_v:v\in\F_k^{k-1}\}$ is a lifting family for the orbit of $B$.
\end{proposition}

\begin{proof}
The orbit consists of the $r$ sets $B+x$ for $0\le x<r$, and these sets partition $\Z_m$. For each $x$, the $k$ blocks with $g\in\F_k$ partition $(B+x)\times\F_k$. A lift of $B+x$ is determined by the elements $h_0,\dots,h_{k-1}$ that it takes from the fibers over $x_0+x,\dots,x_0+x+(k-1)r$. It lies in $\mathcal{C}_v$ if and only if $v_j=h_j-h_0$ for $1\le j<k$, and then it is the block with $g=h_0$.
\end{proof}

We measure running time in the unit-cost RAM model. In this model, an element of $\Z_m$ occupies one word, and an addition in $\Z_m$ takes constant time. Since $k$ is a constant, the constants in running times may depend on $k$. Every field in our constructions has an order $q$ bounded in terms of $k$. Every vector space is $\F_q^r$ for some $r$ bounded in terms of $k$. We precompute the addition and multiplication tables of $\F_q$. Then a field operation takes constant time, and so does an inner product in $\F_q^r$. Every other table we use also has size bounded in terms of $k$. Each lifting family that we construct consists of classes $\mathcal{C}_\gamma$, indexed by the elements $\gamma$ of a finite set. We call $\gamma$ the \emph{parameter} of $\mathcal{C}_\gamma$. In each construction, the block of a class indexed by $x\in\Z_m$ consists of points over $x+b$, where $b$ ranges over the support of the orbit representative. Each of these points is obtained from the parameter of the class and from values stored at $x+b$ by a bounded number of field operations and table lookups. A parallel class has $m$ blocks, so it can be written down in $O(m)$ time once the stored values are available. The next lemma adds up the cost of computing the stored values over all orbits.

\begin{lemma}\label{lem:time}
Suppose that every orbit $\mathcal{O}$ has a lifting family with the following property. After $O(m)$ preprocessing, each class of the family can be written down in $O(m)$ time from its parameter. Then the $\BP(km,k)$ of Lemma~\ref{lem:union} can be listed in $O\big(\binom{km}{k}\big)$ time, and each of its classes can be produced in $O(m)$ time from the orbit representative and the parameter of the class.
\end{lemma}

\begin{proof}
Every orbit contains a multiset whose support contains $0$. We list these $O(m^{k-1})$ multisets. Each orbit has at most $k$ of them, and we keep the least. This gives the orbit representatives in $O(m^{k-1})$ time. The preprocessing then takes $O(m^k)$ time in total. The classes contain $m\binom{km-1}{k-1}=\binom{km}{k}$ blocks in all. Since $m^k\le\binom{km}{k}$, the listing takes $O\big(\binom{km}{k}\big)$ time.
\end{proof}

\subsection{Colorings and the Window Lemma}

For $d\in\Z_m\setminus\{0\}$, let $G_d$ be the graph with vertex set $\Z_m$ in which $x$ and $x+d$ are adjacent for every $x$.

\begin{lemma}\label{lem:color}
For every $d\in\Z_m\setminus\{0\}$, a proper coloring $c:\Z_m\to\{0,1,2\}$ of $G_d$ can be computed in $O(m)$ time.
\end{lemma}

\begin{proof}
If $2d=0$, then $G_d$ is a perfect matching, and we color the ends of every edge by $0$ and $1$. Otherwise, $G_d$ is a disjoint union of cycles $x,x+d,\dots,x+(L-1)d$, where $L=m/\gcd(m,d)\ge 3$. On each cycle, we color $x+jd$ by $j\bmod 2$. When $L$ is odd, we then recolor $x+(L-1)d$ by $2$.
\end{proof}

In several constructions, the points of a multiset must receive linearly independent vectors, simultaneously for all translates of the multiset. The following lemma provides such vectors.

\begin{lemma}[Window Lemma]\label{lem:window}
Let $q$ be a prime power, and let $o_1,\dots,o_r$ be distinct elements of $\Z_m$ with $r\le q$. There is a map $w:\Z_m\to\F_q^r$ such that, for every $x\in\Z_m$, the vectors $w(x+o_1),\dots,w(x+o_r)$ form a basis of $\F_q^r$. Such a map can be computed in $O(m)$ time, with a constant depending only on $q$ and $r$.
\end{lemma}

\begin{proof}
We define $w(0),w(1),\dots,w(m-1)$ in turn. Throughout, we maintain the following property: for every $x$, the vectors already defined at the points $x+o_1,\dots,x+o_r$ are linearly independent. The point $j$ is among these points for the $r$ values $x=j-o_1,\dots,j-o_r$. Suppose that $w(j)$ is to be defined, and let $x$ be one of these values. At most $r-1$ other points of $x+o_1,\dots,x+o_r$ carry vectors, and these vectors are linearly independent. They span a subspace with at most $q^{r-1}-1$ nonzero vectors. We claim that
\begin{equation}\label{eq:window}
r\big(q^{r-1}-1\big)<q^r-1.
\end{equation}
For $r=1$, the left side of \eqref{eq:window} is $0$, and the right side is $q-1\ge1$. For $r\ge2$, the bound $r\le q$ gives $r\big(q^{r-1}-1\big)\le q^r-r<q^r-1$. By \eqref{eq:window}, some nonzero vector of $\F_q^r$ avoids all $r$ subspaces, and we take it as $w(j)$. Each step tests at most $q^r$ candidates. Each test uses Gaussian elimination to check that the candidate is independent of the vectors already defined in each of the $r$ translates. This uses $O(r^4)$ field operations per candidate. Hence each step takes time depending only on $q$ and $r$, and the $m$ steps take $O(m)$ time.
\end{proof}

\section{Quadruples with a Repeated Point}

This section and the next prove Theorem~\ref{thm:main} for $k=4$. We write $\F_4=\{0,1,\omega,\omega^2\}$, where $\omega^2=\omega+1$. A multiset of size $4$ has shape $(4)$, $(3,1)$, $(2,2)$, $(2,1,1)$, or $(1,1,1,1)$. The following lemma lists the orbits.

\begin{lemma}\label{lem:orbits}
The $\Z_m$-orbits of multisets of size $4$ with elements in $\Z_m$ are the following.
\begin{enumerate}
\item[(i)] Shape $(4)$: the orbit of $\{0,0,0,0\}$.
\item[(ii)] Shape $(3,1)$: the orbits of $\{0,0,0,d\}$ for $d\in\Z_m\setminus\{0\}$, each of size $m$.
\item[(iii)] Shape $(2,2)$: the orbits of $\{0,0,d,d\}$. Here $d$ and $-d$ give the same orbit. This orbit has size $m$ if $2d\ne 0$, and size $m/2$ if $2d=0$.
\item[(iv)] Shape $(2,1,1)$: the orbits of $\{0,0,a,b\}$ for $2$-subsets $\{a,b\}\subseteq\Z_m\setminus\{0\}$, each of size $m$.
\item[(v)] Shape $(1,1,1,1)$: the orbits of $4$-subsets $B\subseteq\Z_m$. The stabilizer of $B$ has order $4$ if and only if $m=4r$ and $B=x+\{0,r,2r,3r\}$. It has order $2$ if and only if $m=2s$ and $B=\{x,x+s,y,y+s\}$, where $2(y-x)\not\equiv 0\pmod s$. In all other cases, it has order $1$.
\end{enumerate}
\end{lemma}

\begin{proof}
In shapes $(4)$, $(3,1)$, and $(2,1,1)$, a unique element has the largest multiplicity. Hence the stabilizer is trivial, and translating that element to $0$ gives the stated representatives. In shape $(2,2)$, translating either element to $0$ gives $d$ or $-d$. The stabilizer is nontrivial if and only if $\{0,d\}+d=\{0,d\}$, that is, if and only if $2d=0$. In shape $(1,1,1,1)$, the set $B$ is a union of cosets of its stabilizer. Hence the order of the stabilizer divides $4$. If the stabilizer has order $4$, then $B$ is one of its cosets. If it has order $2$, then $m=2s$, and the stabilizer is $\{0,s\}$. In this case, $B=\{x,x+s,y,y+s\}$, where $y-x\not\equiv0\pmod s$. Such a set is a coset of the subgroup of order $4$ if and only if $y-x\equiv s/2\pmod s$, that is, if and only if $2(y-x)\equiv0\pmod s$.
\end{proof}

For shape $(4)$, the class of fibers is a lifting family.

\subsection{Shapes \texorpdfstring{$(3,1)$}{(3,1)} and \texorpdfstring{$(2,2)$}{(2,2)}}

For shape $(3,1)$, the block over $x$ takes three elements of the fiber over $x$ and one element of the fiber over $x+d$.

\begin{proposition}\label{prop:31}
Let $d\in\Z_m\setminus\{0\}$, let $c$ be a proper coloring of $G_d$ as in Lemma~\ref{lem:color}, and let $z_0=(1,0)$, $z_1=(0,1)$, and $z_2=(1,1)$ in $\F_4^2$. For $\gamma\in\F_4^2$ and $x\in\Z_m$, put $g_\gamma(x)=z_{c(x)}\cdot\gamma$, and let
\[
\mathcal{C}_\gamma=\Big\{\big(\{x\}\times(\F_4\setminus\{g_\gamma(x)\})\big)\cup\big\{(x+d,g_\gamma(x+d))\big\} : x\in\Z_m\Big\}.
\]
Then $\{\mathcal{C}_\gamma:\gamma\in\F_4^2\}$ is a lifting family for the orbit of $\{0,0,0,d\}$.
\end{proposition}

\begin{proof}
A point $(y,g)$ lies in the block of $\mathcal{C}_\gamma$ indexed by $y$ if $g\ne g_\gamma(y)$. Otherwise, it lies in the block indexed by $y-d$. Hence $\mathcal{C}_\gamma$ is a parallel class. Every multiset in the orbit equals $\{x,x,x,x+d\}$ for exactly one $x$. A lift of this multiset is determined by the element $h$ missing from the fiber over $x$ and the element $h'$ taken from the fiber over $x+d$. The class $\mathcal{C}_\gamma$ contains the lift with $(h,h')=(z_{c(x)}\cdot\gamma,\,z_{c(x+d)}\cdot\gamma)$. Since $c(x)\ne c(x+d)$, the vectors $z_{c(x)}$ and $z_{c(x+d)}$ are linearly independent. Hence the map $\gamma\mapsto(h,h')$ is a bijection from $\F_4^2$ to $\F_4^2$.
\end{proof}

\begin{example}
In Example~\ref{ex:run}, take $d=1$. The graph $G_1$ is a triangle, colored $c(0)=0$, $c(1)=1$, and $c(2)=2$ by Lemma~\ref{lem:color}. For $\gamma=(1,0)$, we have $g_\gamma(0)=1$, $g_\gamma(1)=0$, and $g_\gamma(2)=1$. The class $\mathcal{C}_\gamma$ consists of the blocks
\[
\{(0,0),(0,\omega),(0,\omega^2),(1,0)\},\quad \{(1,1),(1,\omega),(1,\omega^2),(2,1)\},\quad\text{and}\quad \{(2,0),(2,\omega),(2,\omega^2),(0,1)\}.
\]
Each fiber gives three elements to its own block and its fourth element to the block over the previous point.
\end{example}

For shape $(2,2)$, let $\pi$ be a bijection from $\Z_6$ to the set of $2$-subsets of $\F_4$. For $P\subseteq\F_4$, write $\overline{P}=\F_4\setminus P$.

\begin{proposition}\label{prop:22}
Let $d\in\Z_m\setminus\{0\}$.
\begin{enumerate}
\item[(i)] Suppose that $2d\ne 0$, and let $c$ be a proper coloring of $G_d$ as in Lemma~\ref{lem:color}. For $(\alpha,\beta)\in\Z_6^2$ and $x\in\Z_m$, let $\lambda(x)$ be $\alpha$, $\beta$, or $\alpha+\beta$ according as $c(x)$ is $0$, $1$, or $2$. Let
\[
\mathcal{C}_{\alpha,\beta}=\Big\{\big(\{x\}\times\pi(\lambda(x))\big)\cup\big(\{x+d\}\times\overline{\pi(\lambda(x+d))}\big) : x\in\Z_m\Big\}.
\]
Then $\{\mathcal{C}_{\alpha,\beta}:(\alpha,\beta)\in\Z_6^2\}$ is a lifting family for the orbit of $\{0,0,d,d\}$.
\item[(ii)] Suppose that $m=2s$ and $d=s$. For $2$-subsets $P$ and $P'$ of $\F_4$, let
\[
\mathcal{D}_{P,P'}=\Big\{\big(\{x\}\times P\big)\cup\big(\{x+s\}\times P'\big),\ \big(\{x\}\times \overline{P}\big)\cup\big(\{x+s\}\times \overline{P'}\big) : 0\le x<s\Big\}.
\]
Then the distinct classes $\mathcal{D}_{P,P'}$ form a lifting family for the orbit of $\{0,0,s,s\}$.
\end{enumerate}
\end{proposition}

\begin{proof}
For part (i), a point $(y,g)$ lies in the block indexed by $y$ if $g\in\pi(\lambda(y))$. Otherwise, it lies in the block indexed by $y-d$. Hence $\mathcal{C}_{\alpha,\beta}$ is a parallel class. Since $2d\ne0$, every multiset in the orbit equals $\{x,x,x+d,x+d\}$ for exactly one $x$. A lift of this multiset is determined by the $2$-subsets that it takes from the fibers over $x$ and $x+d$. The class $\mathcal{C}_{\alpha,\beta}$ contains the lift taking $\pi(\lambda(x))$ and $\overline{\pi(\lambda(x+d))}$. As $c(x)\ne c(x+d)$, the pair $(\lambda(x),\lambda(x+d))$ consists of two of the three elements $\alpha$, $\beta$, and $\alpha+\beta$, in some order. Any two of these elements determine $(\alpha,\beta)$.

For part (ii), the orbit consists of the $s$ multisets $\{x,x,x+s,x+s\}$ for $0\le x<s$. The class $\mathcal{D}_{P,P'}=\mathcal{D}_{\overline{P},\overline{P'}}$ is a parallel class. For each $x$, it contains the lift taking $P$ and $P'$, together with its complementary lift. The $36$ lifts of each multiset form $18$ such complementary pairs.
\end{proof}

\subsection{Shape \texorpdfstring{$(2,1,1)$}{(2,1,1)}}

Let $\{a,b\}\subseteq\Z_m\setminus\{0\}$ be a $2$-subset. In a parallel class for the orbit of $\{0,0,a,b\}$, the fiber over $x$ gives two elements to the block over $x$, one element to the block over $x-a$, and one element to the block over $x-b$. The following maps control these choices.

\begin{lemma}\label{lem:211}
There are maps $\alpha,\beta:\Z_m\to\F_2^5$ such that, for every $x\in\Z_m$, the vectors
\[
\alpha(x),\ \alpha(x+a),\ \beta(x+a),\ \alpha(x+b),\ \beta(x+b)
\]
form a basis of $\F_2^5$. Such maps can be computed in $O(m)$ time.
\end{lemma}

\begin{proof}
Call the five vectors displayed above the vectors of $x$. We define $\alpha(j)$ and $\beta(j)$ for $j=0,1,\dots,m-1$ in turn. Throughout, we maintain the following property: for every $x$, the vectors of $x$ already defined are linearly independent. The point $j$ contributes $\alpha(j)$ to the vectors of $j$. It contributes $\alpha(j)$ and $\beta(j)$ to the vectors of $j-a$, and also to the vectors of $j-b$. Let $S_0$, $S_1$, and $S_2$ be the spans of the vectors already defined of $j$, $j-a$, and $j-b$, respectively. Then $\dim S_0\le 4$, $\dim S_1\le3$, and $\dim S_2\le3$. The property is preserved if
\[
\alpha(j)\notin S_0\cup S_1\cup S_2
\quad\text{and}\quad
\beta(j)\notin \big(S_1+\langle\alpha(j)\rangle\big)\cup\big(S_2+\langle\alpha(j)\rangle\big).
\]
Since all three subspaces in the first union contain $0$, we have $|S_0\cup S_1\cup S_2|\le 16+8+8-2=30$. The two subspaces in the second union have at most $16$ elements each. They share the $2$ elements of $\langle\alpha(j)\rangle$, so their union has at most $30$ elements. As $|\F_2^5|=32$, both choices are possible. Each step tests at most $32$ candidates for $\alpha(j)$ and at most $32$ candidates for $\beta(j)$. Each test is against subspaces spanned by at most $4$ vectors. Hence the $m$ steps take $O(m)$ time.
\end{proof}

Every $2$-subset of $\F_4$ is a coset of $\{0,\varepsilon\}$ for exactly one $\varepsilon\in\F_4^*$, namely the sum of its two elements. For $\varepsilon\in\F_4^*$, the elements $\varepsilon$ and $\omega\varepsilon$ form a basis of $\F_4$ over $\F_2$. For $\nu,o\in\F_2$, we define
\[
S_\varepsilon(\nu)=\{\nu\omega\varepsilon,\ \nu\omega\varepsilon+\varepsilon\},\qquad
u_\varepsilon(\nu,o)=(1+\nu)\,\omega\varepsilon+o\,\varepsilon,
\quad\text{and}\quad
v_\varepsilon(\nu,o)=(1+\nu)\,\omega\varepsilon+(1+o)\,\varepsilon.
\]
Then $\F_4$ is the disjoint union of $S_\varepsilon(\nu)$, $\{u_\varepsilon(\nu,o)\}$, and $\{v_\varepsilon(\nu,o)\}$. Moreover, each of the maps $(\nu,o)\mapsto u_\varepsilon(\nu,o)$ and $(\nu,o)\mapsto v_\varepsilon(\nu,o)$ is a bijection from $\F_2^2$ to $\F_4$.

\begin{proposition}\label{prop:211}
Let $\alpha$ and $\beta$ be as in Lemma~\ref{lem:211}. For $\varepsilon\in\F_4^*$ and $\gamma\in\F_2^5$, put $\nu(x)=\alpha(x)\cdot\gamma$ and $o(x)=\beta(x)\cdot\gamma$. Let $\mathcal{C}_{\varepsilon,\gamma}$ consist of the blocks
\[
\big(\{x\}\times S_\varepsilon(\nu(x))\big)\cup\Big\{\big(x+a,\,u_\varepsilon(\nu(x+a),o(x+a))\big),\ \big(x+b,\,v_\varepsilon(\nu(x+b),o(x+b))\big)\Big\},
\]
for $x\in\Z_m$. Then $\{\mathcal{C}_{\varepsilon,\gamma}:\varepsilon\in\F_4^*,\ \gamma\in\F_2^5\}$ is a lifting family for the orbit of $\{0,0,a,b\}$.
\end{proposition}

\begin{proof}
A point $(y,g)$ lies in the block indexed by $y$, $y-a$, or $y-b$ according as $g$ lies in $S_\varepsilon(\nu(y))$, equals $u_\varepsilon(\nu(y),o(y))$, or equals $v_\varepsilon(\nu(y),o(y))$. Hence $\mathcal{C}_{\varepsilon,\gamma}$ is a parallel class. Every multiset in the orbit equals $\{x,x,x+a,x+b\}$ for exactly one $x$. A lift of this multiset is determined by a $2$-subset $P$ of the fiber over $x$, an element $h$ of the fiber over $x+a$, and an element $h'$ of the fiber over $x+b$. Let $\varepsilon$ be the sum of the two elements of $P$, so that $P=S_\varepsilon(\nu_0)$ for some $\nu_0\in\F_2$. In a class $\mathcal{C}_{\varepsilon',\gamma}$, every $2$-subset taken from a fiber has sum $\varepsilon'$. Hence the lift can lie only in a class $\mathcal{C}_{\varepsilon,\gamma}$. By Lemma~\ref{lem:211}, the map $\gamma\mapsto\big(\nu(x),\nu(x+a),o(x+a),\nu(x+b),o(x+b)\big)$ is a bijection of $\F_2^5$. Hence exactly one $\gamma$ satisfies
\[
\begin{aligned}
\nu(x)&=\nu_0,\\
u_\varepsilon\big(\nu(x+a),o(x+a)\big)&=h,\quad\text{and}\\
v_\varepsilon\big(\nu(x+b),o(x+b)\big)&=h'.
\end{aligned}
\]
\end{proof}

\begin{example}
Let $\varepsilon=1$. The four pairs $(\nu,o)$ split $\F_4$ into $S_1(\nu)$, $u_1(\nu,o)$, and $v_1(\nu,o)$ as follows:
\[
(0,0)\colon\ \{0,1\},\ \omega,\ \omega^2,\qquad
(0,1)\colon\ \{0,1\},\ \omega^2,\ \omega,\qquad
(1,0)\colon\ \{\omega,\omega^2\},\ 0,\ 1,\qquad
(1,1)\colon\ \{\omega,\omega^2\},\ 1,\ 0.
\]
In Example~\ref{ex:run}, the orbit of $\{0,0,1,2\}$ has $a=1$ and $b=2$. Consider a class with $\varepsilon=1$ and a point $y$ with $(\nu(y),o(y))=(1,0)$. This point gives $\{\omega,\omega^2\}$ to the block over $y$. It gives $0$ to the block over $y-1$, and it gives $1$ to the block over $y-2$.
\end{example}

\section{Quadruples with Four Distinct Points}

This section completes the proof of Theorem~\ref{thm:main} for $k=4$. It treats the orbits of $4$-subsets of $\Z_m$ according to the order of their stabilizer, as given by Lemma~\ref{lem:orbits}(v). The case of order $4$ is Proposition~\ref{prop:cosets}.

\subsection{Trivial Stabilizer}

Let $B=\{b_0,b_1,b_2,b_3\}\subseteq\Z_m$ have trivial stabilizer. Then the $m$ translates $B+x$ are distinct, and every point $j$ lies in the four translates $B+(j-b_i)$ for $0\le i\le3$.

\begin{proposition}\label{prop:1111}
Let $\theta_0,\dots,\theta_3$ be the elements of $\F_4$, and let $w:\Z_m\to\F_4^4$ be as in Lemma~\ref{lem:window} with offsets $b_0,b_1,b_2,b_3$. For $\gamma\in\F_4^4$, let
\[
\mathcal{C}_\gamma=\Big\{\big\{(x+b_i,\ \theta_i+w(x+b_i)\cdot\gamma) : 0\le i\le 3\big\} : x\in\Z_m\Big\}.
\]
Then $\{\mathcal{C}_\gamma:\gamma\in\F_4^4\}$ is a lifting family for the orbit of $B$.
\end{proposition}

\begin{proof}
For $0\le i\le3$, the block indexed by $j-b_i$ contains $(j,\theta_i+w(j)\cdot\gamma)$. These four elements exhaust the fiber over $j$, so $\mathcal{C}_\gamma$ is a parallel class. A lift of $B+x$ is determined by the elements $h_0,\dots,h_3$ that it takes from the fibers over $x+b_0,\dots,x+b_3$. The class $\mathcal{C}_\gamma$ contains the lift with $h_i=\theta_i+w(x+b_i)\cdot\gamma$ for every $i$. By Lemma~\ref{lem:window}, the map $\gamma\mapsto(h_0,h_1,h_2,h_3)$ is a bijection of $\F_4^4$.
\end{proof}

\subsection{Stabilizer of Order 2}

Suppose that $m=2s$ and $B=\{x_0,x_0+s,y_0,y_0+s\}$, where $2(y_0-x_0)\not\equiv 0\pmod s$. By Lemma~\ref{lem:orbits}(v), the stabilizer of $B$ has order $2$. The orbit of $B$ consists of the $s$ sets $B+i$ for $0\le i<s$. The point $j$ lies in two of them, namely the set with $i\equiv j-x_0\pmod s$ and the set with $i\equiv j-y_0\pmod s$. Each class constructed below contains two blocks over every set of the orbit.

Write $\F_2^8=\F_2^4\times\F_2^4$, let $e_1,\dots,e_4$ be the standard basis of $\F_2^4$, and let
\[
W_0=\{(u,0)\},\qquad W_1=\{(0,u)\},\quad\text{and}\quad W_2=\{(u,u)\},
\]
where $u$ ranges over $\F_2^4$. For $c\ne c'$, we have $W_c\cap W_{c'}=\{0\}$, and hence $W_c\oplus W_{c'}=\F_2^8$. Let $\delta=(e_1,e_2)$. The vectors $a_{c,h}$ and $b_{c,h}$ in Table~\ref{tab:rows} satisfy $a_{c,h}\cdot\delta=0$ and $b_{c,h}\cdot\delta=1$. Moreover, for each $c$, the vectors $a_{c,0}$, $b_{c,0}$, $a_{c,1}$, and $b_{c,1}$ form a basis of $W_c$.

\begin{table}[ht]
\centering
\caption{Vectors used for orbits with stabilizer of order $2$.}\label{tab:rows}
\begin{tabular}{ccccc}
\toprule
$c$ & $a_{c,0}$ & $b_{c,0}$ & $a_{c,1}$ & $b_{c,1}$\\
\midrule
$0$ & $(e_2,0)$ & $(e_1,0)$ & $(e_3,0)$ & $(e_1+e_4,0)$\\
$1$ & $(0,e_1)$ & $(0,e_2)$ & $(0,e_3)$ & $(0,e_2+e_4)$\\
$2$ & $(e_1+e_2,e_1+e_2)$ & $(e_1,e_1)$ & $(e_3,e_3)$ & $(e_1+e_4,e_1+e_4)$\\
\bottomrule
\end{tabular}
\end{table}

Let $c:\Z_s\to\{0,1,2\}$ be a proper coloring of the graph on $\Z_s$ in which $i$ and $i+(y_0-x_0)$ are adjacent, as in Lemma~\ref{lem:color}. Write every $j\in\Z_m$ as $j=r+hs$, where $0\le r<s$ and $h\in\{0,1\}$. Put $a_j=a_{c(r),h}$ and $b_j=b_{c(r),h}$, and define
\[
\phi_j(z)=(a_j\cdot z)\,\omega+(b_j\cdot z)\in\F_4,\qquad\text{for }z\in\F_2^8.
\]
Then $\phi_j(z+\delta)=\phi_j(z)+1$. Finally, put $\psi(x_0)=\psi(x_0+s)=0$ and $\psi(y_0)=\psi(y_0+s)=\omega$.

\begin{proposition}\label{prop:stab2}
For $z\in\F_2^8$, let $\mathcal{C}_z$ consist of the blocks
\[
\big\{(b+i,\ \psi(b)+\phi_{b+i}(z')) : b\in B\big\},
\]
for $0\le i<s$ and $z'\in\{z,z+\delta\}$. Then the distinct classes $\mathcal{C}_z$ form a lifting family for the orbit of $B$.
\end{proposition}

\begin{proof}
Consider the set $B+i$ with $j-i\in\{x_0,x_0+s\}$. The point $j$ gives the elements $\phi_j(z)$ and $\phi_j(z)+1$ to the two blocks over this set. Similarly, it gives $\omega+\phi_j(z)$ and $\omega+\phi_j(z)+1$ to the two blocks over the set with $j-i\in\{y_0,y_0+s\}$. These four elements exhaust $\F_4$, so $\mathcal{C}_z$ is a parallel class.

Let $r$ be the residue of $x_0+i$ modulo $s$. The points $x_0+i$ and $x_0+i+s$ of $B+i$ have residue $r$ and different values of $h$. The points $y_0+i$ and $y_0+i+s$ have residue $r+(y_0-x_0)$ and different values of $h$. As $c(r)\ne c(r+y_0-x_0)$, the eight vectors $a_j$ and $b_j$ with $j\in B+i$ consist of a basis of $W_c$ and a basis of $W_{c'}$, for some $c\ne c'$. Hence they form a basis of $\F_2^8$. Therefore the map $z\mapsto\big(\psi(b)+\phi_{b+i}(z)\big)_{b\in B}$ is a bijection from $\F_2^8$ to the lifts of $B+i$. Thus every lift arises from exactly one $z$. It lies in the class $\mathcal{C}_z=\mathcal{C}_{z+\delta}$, and it does not lie in any other class.
\end{proof}

\begin{proof}[Proof of Theorem~\ref{thm:main} for $k=4$]
By Lemma~\ref{lem:orbits}, every orbit has a lifting family given by the class of fibers or by one of Propositions~\ref{prop:cosets}, \ref{prop:31}, \ref{prop:22}, \ref{prop:211}, \ref{prop:1111}, and~\ref{prop:stab2}. Their data are computed in $O(m)$ time by Lemmas~\ref{lem:color}, \ref{lem:window}, and~\ref{lem:211}. Hence Lemmas~\ref{lem:union} and~\ref{lem:time} apply.
\end{proof}

\section{Reduction to Class Assignments for Prime \texorpdfstring{$k$}{k}}

In this section and the next, $k=p$ is prime. Then $\F_p$ acts freely by translation on its proper nonempty subsets. The Window Lemma provides the translations. It then remains to choose translation classes of subsets of $\F_p$.

\subsection{Templates and Class Assignments}

\begin{lemma}\label{lem:orbitsp}
Every $\Z_m$-orbit of multisets of size $p$ has trivial stabilizer, except the orbit of a coset of the subgroup of order $p$ when $p$ divides $m$.
\end{lemma}

\begin{proof}
A multiset has constant multiplicity on every coset of its stabilizer, so the order of the stabilizer divides $p$.
\end{proof}

The class of fibers is a lifting family for the orbit of the fibers, and Proposition~\ref{prop:cosets} gives lifting families for the coset orbits. Every other orbit is represented by a multiset $M$ with support $\{b_1,\dots,b_r\}$, where $b_1,\dots,b_r$ are distinct elements of $\Z_m$. Let $\mu_i$ be the multiplicity of $b_i$ in $M$. Then $0<\mu_i<p$ for every $i$, and $\mu_1+\dots+\mu_r=p$. In particular, $r\le p$. We call $1,\dots,r$ the \emph{roles} of $M$.

\begin{definition}
For $0<\mu<p$, the set $R_\mu$ consists of the \emph{translation classes} of $\mu$-subsets of $\F_p$, that is, the orbits of $\F_p$ acting on these subsets by translation.
\end{definition}

\begin{lemma}\label{lem:free}
For $0<\mu<p$, the group $\F_p$ acts freely by translation on the $\mu$-subsets of $\F_p$, and $|R_\mu|=\binom{p}{\mu}/p$.
\end{lemma}

\begin{proof}
If $S+e=S$ with $e\ne0$, then $S$ is a union of cosets of the subgroup generated by $e$, which is $\F_p$, so $S$ is empty or equal to $\F_p$.
\end{proof}

\begin{definition}
A \emph{template} for $M$ is a sequence $T_1,\dots,T_r$ of pairwise disjoint subsets of $\F_p$ with $|T_i|=\mu_i$. Its \emph{class vector} is the sequence of the translation classes of $T_1,\dots,T_r$. An element of $R_{\mu_1}\times\dots\times R_{\mu_r}$ is \emph{realizable} if it is the class vector of some template.
\end{definition}

For every realizable $\kappa$, we take $\tau(\kappa)=(\tau_1(\kappa),\dots,\tau_r(\kappa))$ to be the lexicographically least template with class vector $\kappa$.

\begin{definition}
A \emph{class assignment} for the orbit of $M$ consists of a finite set $\Pi$ and, for every $\pi\in\Pi$ and $y\in\Z_m$, a realizable class vector $\kappa^\pi(y)$. It must satisfy the following condition: for every $x\in\Z_m$, the map
\[
\pi\mapsto\big(\kappa^\pi(x+b_1)_1,\ \dots,\ \kappa^\pi(x+b_r)_r\big)
\]
is a bijection from $\Pi$ to $R_{\mu_1}\times\dots\times R_{\mu_r}$.
\end{definition}

The point $x+b_i$ contributes only the $i$th entry of its class vector to the multiset over $x$. Nevertheless, its whole class vector must be realizable, because its other entries go to the multisets over $x+b_i-b_j$ for $j\ne i$.

\begin{proposition}\label{prop:reduction}
Let $(\Pi,\kappa)$ be a class assignment for the orbit of $M$, and let $w:\Z_m\to\F_p^r$ be as in Lemma~\ref{lem:window} with offsets $b_1,\dots,b_r$. For $\pi\in\Pi$ and $\gamma\in\F_p^r$, put $g(y)=w(y)\cdot\gamma$ and $\tau^\pi(y)=\tau(\kappa^\pi(y))$. Let $\mathcal{C}_{\pi,\gamma}$ consist of the blocks
\[
\bigcup_{i=1}^r\{x+b_i\}\times\big(g(x+b_i)+\tau_i^\pi(x+b_i)\big),
\]
for $x\in\Z_m$. Then $\{\mathcal{C}_{\pi,\gamma}:\pi\in\Pi,\ \gamma\in\F_p^r\}$ is a lifting family for the orbit of $M$.
\end{proposition}

\begin{proof}
For $1\le i\le r$, the point $y$ gives the set $g(y)+\tau_i^\pi(y)$ to the block indexed by $y-b_i$. These sets partition $\F_p$, so $\mathcal{C}_{\pi,\gamma}$ is a parallel class. A lift of $M+x$ is determined by subsets $S_1,\dots,S_r$ of the fibers over $x+b_1,\dots,x+b_r$ with $|S_i|=\mu_i$. Their class vector determines $\pi$. By Lemma~\ref{lem:free}, the equations $S_i=g(x+b_i)+\tau_i^\pi(x+b_i)$ then determine $g(x+b_1),\dots,g(x+b_r)$. By Lemma~\ref{lem:window}, these values determine $\gamma$.
\end{proof}

\begin{example}\label{ex:p5}
Let $p=5$, and let $M=\{0,0,1,1,2\}$. This multiset has shape $(2,2,1)$, and its roles $1$, $2$, and $3$ sit at $b_1=0$, $b_2=1$, and $b_3=2$. The set $R_2$ has two classes, represented by $\{0,1\}$ and $\{0,2\}$, and $R_1$ has one. The template $\{0,1\}$, $\{2,4\}$, $\{3\}$ has as its class vector the classes of $\{0,1\}$, $\{0,2\}$, and $\{0\}$. Consider a point $y$ with this template and $g(y)=3$ in the construction of Proposition~\ref{prop:reduction}. It gives $3+\{0,1\}=\{3,4\}$ to the block over $y$. It gives $3+\{2,4\}=\{0,2\}$ to the block over $y-1$, and it gives $3+\{3\}=\{1\}$ to the block over $y-2$.
\end{example}

\subsection{Three Class Assignments}

A role $i$ is \emph{nontrivial} if $|R_{\mu_i}|>1$, that is, if $2\le\mu_i\le p-2$. The other roles are \emph{trivial}. Let $I$ denote the set of nontrivial roles. A trivial role has a single class, so only the entries of class vectors indexed by $I$ need to be chosen.

\begin{lemma}[Labels]\label{lem:labels}
Suppose that $I$ is the disjoint union of sets $I_1,\dots,I_\ell$. Suppose further that, for every $j$, there is a prime power $q_j\ge|I_j|$ with $|R_{\mu_i}|=q_j$ for all $i\in I_j$. For $i\in I_j$, let $\beta_i:\F_{q_j}\to R_{\mu_i}$ be a bijection. Assume that, for every $(v_1,\dots,v_\ell)\in\F_{q_1}\times\dots\times\F_{q_\ell}$, the class vector with $i$th entry $\beta_i(v_j)$ for $i\in I_j$ is realizable. Let $w_j:\Z_m\to\F_{q_j}^{|I_j|}$ be as in Lemma~\ref{lem:window}, with offsets $b_i$ for $i\in I_j$. For $\eta=(\eta_1,\dots,\eta_\ell)$ with $\eta_j\in\F_{q_j}^{|I_j|}$, let $\kappa^\eta(y)$ be the class vector with $i$th entry $\beta_i(w_j(y)\cdot\eta_j)$ for $i\in I_j$. Then $\kappa$ is a class assignment.
\end{lemma}

\begin{proof}
Let $x\in\Z_m$. For every $j$, the map $\eta_j\mapsto(w_j(x+b_i)\cdot\eta_j)_{i\in I_j}$ is a bijection by Lemma~\ref{lem:window}. Composing these maps with the bijections $\beta_i$ gives the required bijection.
\end{proof}

\begin{lemma}[Global Part]\label{lem:global}
Let $i_0\in I$. Suppose that, for every $A\in R_{\mu_{i_0}}$, data as in Lemma~\ref{lem:labels} are given for the roles in $I\setminus\{i_0\}$. The sets $I_j$ and the orders $q_j$ do not depend on $A$, but the bijections $\beta_i^A$ may depend on $A$. Assume that every class vector with $i_0$th entry $A$ and $i$th entry $\beta_i^A(v_j)$, for $i\in I_j$, is realizable. Let $\kappa^{A,\eta}(y)$ be the class vector with $i_0$th entry $A$ and $i$th entry $\beta_i^A(w_j(y)\cdot\eta_j)$, for $i\in I_j$. Then $\kappa$, indexed by the pairs $(A,\eta)$, is a class assignment.
\end{lemma}

\begin{proof}
Let $x\in\Z_m$. The point $x+b_{i_0}$ contributes the $i_0$th entry $A$. Given $A$, the proof of Lemma~\ref{lem:labels} applies to the other roles.
\end{proof}

\begin{lemma}[Color Table]\label{lem:table}
Suppose that $I=\{i_1,i_2\}$, and let $c$ be a proper coloring of $G_{b_{i_2}-b_{i_1}}$ as in Lemma~\ref{lem:color}. Let $H$ be a set of size $|R_{\mu_{i_1}}|\,|R_{\mu_{i_2}}|$. For $c'\in\{0,1,2\}$ and $\eta\in H$, let $\mathcal{T}(c',\eta)$ be a realizable class vector. Suppose that, for all distinct $c'$ and $c''$, the map $\eta\mapsto\big(\mathcal{T}(c',\eta)_{i_1},\mathcal{T}(c'',\eta)_{i_2}\big)$ is a bijection from $H$ to $R_{\mu_{i_1}}\times R_{\mu_{i_2}}$. Then $\kappa^\eta(y)=\mathcal{T}(c(y),\eta)$ defines a class assignment.
\end{lemma}

\begin{proof}
For every $x$, the points $x+b_{i_1}$ and $x+b_{i_2}$ are adjacent in $G_{b_{i_2}-b_{i_1}}$, so they have distinct colors.
\end{proof}

\section{Class Assignments for \texorpdfstring{$k=3$, $5$, and $7$}{k = 3, 5, and 7}}

This section completes the proof of Theorem~\ref{thm:main} by giving a class assignment for every orbit of Proposition~\ref{prop:reduction}. For $p\in\{3,5,7\}$, we have $|R_1|=|R_{p-1}|=1$. When $p=5$, we have $|R_2|=|R_3|=2$. When $p=7$, we have $|R_2|=|R_5|=3$ and $|R_3|=|R_4|=5$. These are prime powers, so Lemma~\ref{lem:labels} is available with the fields $\F_2$, $\F_3$, and $\F_5$.

\subsection{Triples and Quintuples}

For $p=3$, every role is trivial, and the one-element set $\Pi$ with the unique class vector is a class assignment.

For $p=5$, the shapes $(4,1)$ and $(1,1,1,1,1)$ do not have a nontrivial role. The shapes $(3,1,1)$ and $(2,1,1,1)$ have one nontrivial role. For them, every class vector is realizable, because singletons complete any $3$-subset or $2$-subset to a template. Hence Lemma~\ref{lem:labels} applies with $I_1=I$ and $q_1=2$. For the shape $(3,2)$, Lemma~\ref{lem:labels} applies with $I_1=I$ and $q_1=2$. Here $\beta_1$ is any bijection, and $\beta_2(v)$ is the class of the complement of a representative of $\beta_1(v)$. For the shape $(2,2,1)$, we represent $R_2$ by $\{0,1\}$ and $\{0,2\}$. All four class vectors are realizable, by the templates
\[
\{0,1\},\{2,3\},\{4\},\quad \{0,1\},\{2,4\},\{3\},\quad \{0,2\},\{3,4\},\{1\},\quad\text{and}\quad \{0,2\},\{1,3\},\{4\}.
\]
Hence Lemma~\ref{lem:labels} applies with $I_1=I$, $q_1=2$, and $\beta_1=\beta_2$.

\subsection{Septuples}

For $p=7$, we represent $R_2$ by the sets $\{0,e\}$ for $e\in\{1,2,3\}$. We call $e$ the \emph{difference class} of the $2$-subsets $\{u,u+e\}$ and $\{u,u-e\}$. We represent $R_3$ by $\{0,1,2\}$, $\{0,1,3\}$, $\{0,1,4\}$, $\{0,1,5\}$, and $\{0,2,4\}$. We represent $R_4$ by $\{0,1,2,3\}$, $\{0,1,2,4\}$, $\{0,1,2,5\}$, $\{0,1,3,4\}$, and $\{0,1,3,5\}$, and we index these representatives by $0,\dots,4$ in this order. Realizability rests on the following facts.

\begin{lemma}\label{lem:f7}
\begin{enumerate}
\item[(i)] For every $e\in\{1,2,3\}$, every $4$-subset of $\F_7$ contains a $2$-subset of difference class $e$.
\item[(ii)] For all $e_1,e_2,e_3\in\{1,2,3\}$, there are pairwise disjoint $2$-subsets of $\F_7$ of difference classes $e_1$, $e_2$, and $e_3$.
\item[(iii)] In each row of Table~\ref{tab:331}, the two $3$-subsets are disjoint, and each column contains every class of $R_3$ once.
\item[(iv)] In each row of Table~\ref{tab:322}, each of the three splittings partitions $\F_7\setminus A$. The first $2$-subsets of the three splittings have difference classes $1$, $2$, and $3$ in some order, and so do the second $2$-subsets.
\end{enumerate}
\end{lemma}

\begin{proof}
For (i), consider the graph on $\F_7$ in which $u$ and $u+e$ are adjacent. It is a cycle of length $7$, so its independent sets have at most $3$ elements. For (ii), multiplication by $2$ preserves disjointness and permutes the difference classes as $1\mapsto2\mapsto3\mapsto1$, since $2\cdot3=-1$. Up to this permutation, every multiset $\{e_1,e_2,e_3\}$ is one of $\{1,1,1\}$, $\{1,1,2\}$, $\{1,1,3\}$, and $\{1,2,3\}$. These four multisets are realized by
\[
\{0,1\},\{2,3\},\{4,5\},\quad \{0,1\},\{2,3\},\{4,6\},\quad \{0,1\},\{3,4\},\{2,5\},\quad\text{and}\quad \{0,1\},\{2,4\},\{3,6\},
\]
respectively. Parts (iii) and (iv) are read off the tables.
\end{proof}

Part (ii) of Lemma~\ref{lem:f7} is the case $p=7$ of a conjecture of Meszka \cite{Rosa2015}. Let $p=2n+1$ be prime. Meszka conjectured that, for all $e_1,\dots,e_n\in\{1,\dots,n\}$, there are pairwise disjoint $2$-subsets $\{u_1,u_1+e_1\},\dots,\{u_n,u_n+e_n\}$ of $\F_p$. Pasotti and Pellegrini \cite{PasottiPellegrini2016} verified this conjecture by computer for $p\le23$.

\begin{table}[ht]
\centering
\caption{A matching of $R_3$ with itself by disjoint representatives, used for the shape $(3,3,1)$.}\label{tab:331}
\begin{tabular}{ll}
\toprule
first $3$-subset & second $3$-subset\\
\midrule
$\{0,1,2\}$ & $\{3,4,5\}$\\
$\{0,1,3\}$ & $\{2,5,6\}$\\
$\{0,1,4\}$ & $\{2,3,5\}$\\
$\{0,1,5\}$ & $\{2,4,6\}$\\
$\{0,2,4\}$ & $\{3,5,6\}$\\
\bottomrule
\end{tabular}
\end{table}

\begin{table}[ht]
\centering
\caption{For each $3$-subset $A$, three splittings of $\F_7\setminus A$ into two $2$-subsets, used for the shape $(3,2,2)$.}\label{tab:322}
\begin{tabular}{llll}
\toprule
$A$ & column 1 & column 2 & column 3\\
\midrule
$\{0,1,2\}$ & $\{4,5\},\{3,6\}$ & $\{3,5\},\{4,6\}$ & $\{3,6\},\{4,5\}$\\
$\{0,1,3\}$ & $\{5,6\},\{2,4\}$ & $\{4,6\},\{2,5\}$ & $\{2,6\},\{4,5\}$\\
$\{0,1,4\}$ & $\{2,3\},\{5,6\}$ & $\{3,5\},\{2,6\}$ & $\{2,6\},\{3,5\}$\\
$\{0,1,5\}$ & $\{2,3\},\{4,6\}$ & $\{2,4\},\{3,6\}$ & $\{2,6\},\{3,4\}$\\
$\{0,2,4\}$ & $\{5,6\},\{1,3\}$ & $\{1,3\},\{5,6\}$ & $\{1,5\},\{3,6\}$\\
\bottomrule
\end{tabular}
\end{table}

\begin{table}[ht]
\centering
\caption{The color table for the shape $(4,2,1)$. The entry in row $\eta$ and column $c'$ is $(a,e)$. Here $a$ is the index of the representative of $R_4$ for the $4$-part, and $e$ is the difference class of the $2$-part.}\label{tab:421}
\begin{tabular}{cccc}
\toprule
$\eta$ & $c'=0$ & $c'=1$ & $c'=2$\\
\midrule
0 & (0,2) & (2,1) & (0,1)\\
1 & (3,3) & (0,1) & (4,2)\\
2 & (1,1) & (0,2) & (2,3)\\
3 & (2,3) & (4,3) & (1,3)\\
4 & (3,1) & (3,3) & (0,1)\\
5 & (1,3) & (2,3) & (2,2)\\
6 & (3,1) & (2,2) & (3,3)\\
7 & (2,1) & (1,2) & (1,1)\\
8 & (1,2) & (0,1) & (2,1)\\
9 & (2,2) & (3,1) & (1,2)\\
10 & (0,2) & (1,3) & (4,3)\\
11 & (4,3) & (3,1) & (3,3)\\
12 & (4,3) & (1,2) & (0,2)\\
13 & (4,2) & (4,3) & (3,1)\\
14 & (0,1) & (4,2) & (4,2)\\
\bottomrule
\end{tabular}
\end{table}

The $14$ shapes of $7$ other than $(7)$ are treated as follows.
\begin{enumerate}
\item[(i)] The shapes $(6,1)$ and $(1,1,1,1,1,1,1)$ do not have a nontrivial role.
\item[(ii)] The shapes $(5,1,1)$, $(4,1,1,1)$, $(3,1,1,1,1)$, and $(2,1,1,1,1,1)$ have one nontrivial role. Every class vector is realizable, and Lemma~\ref{lem:labels} applies with $I_1=I$.
\item[(iii)] For the shapes $(5,2)$ and $(4,3)$, Lemma~\ref{lem:labels} applies with $I_1=I$. Here $\beta_2(v)$ is the class of the complement of a representative of $\beta_1(v)$.
\item[(iv)] For the shapes $(2,2,1,1,1)$ and $(2,2,2,1)$, the nontrivial roles are the $2$-parts, and there are at most three of them. By Lemma~\ref{lem:f7}(ii), every class vector is realizable. Hence Lemma~\ref{lem:labels} applies with $I_1=I$ and $q_1=3$. Here $\beta_i(v)$ is the difference class $v+1$, where $v\in\F_3$ is read as an element of $\{0,1,2\}$.
\item[(v)] For the shape $(3,2,1,1)$, every class vector is realizable. Indeed, Lemma~\ref{lem:f7}(i) applies to the complement of a translate of the $3$-part. Hence Lemma~\ref{lem:labels} applies with $I_1$ consisting of the $3$-part and $q_1=5$, and with $I_2$ consisting of the $2$-part and $q_2=3$.
\item[(vi)] For the shape $(3,3,1)$, Lemma~\ref{lem:labels} applies with $I_1=I$ and $q_1=5$. Here $\beta_1$ is any bijection, and $\beta_2(v)$ is the class matched with $\beta_1(v)$ in Table~\ref{tab:331}.
\item[(vii)] For the shape $(3,2,2)$, Lemma~\ref{lem:global} applies, where $i_0$ is the $3$-part, $I_1$ consists of the two $2$-parts, and $q_1=3$. Let $A$ be the class of a $3$-subset in Table~\ref{tab:322}. The element $v\in\F_3$ selects the splitting in column $v+1$, and $\beta_i^A(v)$ is the difference class of the $i$th $2$-subset of that splitting.
\item[(viii)] For the shape $(4,2,1)$, Lemma~\ref{lem:table} applies with $H=\{0,\dots,14\}$ and Table~\ref{tab:421}. The entries of Table~\ref{tab:421} are realizable, and its bijectivity condition is checked directly. Lemma~\ref{lem:global} does not apply to this shape, since some class vectors are not realizable. For instance, the complement of every translate of $\{0,1,2,3\}$ is a translate of $\{4,5,6\}$. The $2$-subsets of $\{4,5,6\}$ have difference classes $1$ and $2$ only.
\end{enumerate}

\begin{proof}[Proof of Theorem~\ref{thm:main} for $k\in\{3,5,7\}$]
By Lemma~\ref{lem:orbitsp}, every orbit has a lifting family given by the class of fibers, by Proposition~\ref{prop:cosets}, or by Proposition~\ref{prop:reduction} with the class assignments above. Their data are computed in $O(m)$ time by Lemmas~\ref{lem:color} and~\ref{lem:window}. Hence Lemmas~\ref{lem:union} and~\ref{lem:time} apply.
\end{proof}

\section{Conclusion}

Theorem~\ref{thm:main} answers the question left open by Chee et al.\ \cite{CheeEtAl2021}. Every $n$ divisible by $4$ admits an explicit $\BP(n,4)$ that can be listed in time linear in its size. Orbit lifting gives all these partitions by one direct construction. This construction does not use recursion on smaller Baranyai partitions or auxiliary designs. The same method gives a new efficient construction for $k=3$ and the first efficient constructions for $k=5$ and $k=7$. In every case, a single parallel class is produced in time linear in $n$. It is obtained by evaluating linear maps over small finite fields.

For a prime $k=p$, Proposition~\ref{prop:reduction} reduces the problem to class assignments. The cardinality requirements of Lemma~\ref{lem:labels} are satisfied when each $|R_\mu|$ is a prime power at least the number of roles that use $R_\mu$. Products of fields extend this to the case where every prime-power factor of $|R_\mu|$ has this property. The lemma then yields a class assignment whenever its realizability hypothesis also holds. For $p=11$, we have $|R_2|=5$, $|R_3|=15$, $|R_4|=30$, and $|R_5|=42$. These sets are used by at most $5$, $3$, $2$, and $2$ roles, respectively. Hence only realizability remains to be examined. For the shapes of $11$ whose nontrivial parts all have size $2$, every class vector is realizable by the case $p=11$ of Meszka's conjecture, which Pasotti and Pellegrini \cite{PasottiPellegrini2016} verified. For $p=13$, however, $|R_2|=6$, and a shape can have six $2$-parts. When $k$ is not a prime power, the shape $(1,\dots,1)$ has $k$ roles. Its translations then need maps as in Lemma~\ref{lem:window} over fields $\F_q$ whose orders $q$ are prime-power factors of $k$, and every such $q$ is smaller than $k$. The missing ingredient is the following statement.

\begin{conjecture}[Window Conjecture]\label{conj:window}
Let $q$ be a prime power, let $r\le m$ be positive integers, and let $o_1,\dots,o_r$ be distinct elements of $\Z_m$. Then there is a map $w:\Z_m\to\F_q^r$ such that, for every $x\in\Z_m$, the vectors $w(x+o_1),\dots,w(x+o_r)$ form a basis of $\F_q^r$.
\end{conjecture}

Conjecture~\ref{conj:window} is equivalent to the following statement: some linear code of length $m$ and dimension $r$ over $\F_q$ has every translate of $\{o_1,\dots,o_r\}$ as an information set. A set of positions is an information set of a code if and only if its complement is an information set of the dual code \cite{MacWilliamsSloane1977}. Hence the conjecture for $\{o_1,\dots,o_r\}$ is equivalent to the conjecture for its complement in $\Z_m$. Lemma~\ref{lem:window} therefore proves the conjecture whenever $r\le q$ or $m-r\le q$. A cyclic code would reduce the $m$ conditions to one. However, a cyclic code of length $m$ and dimension $r$ over $\F_q$ exists only when $z^m-1$ has a divisor of degree $r$ over $\F_q$ \cite{MacWilliamsSloane1977}. For example, take $q=2$ and $m=7$. Over $\F_2$, the irreducible factors of $z^7-1$ have degrees $1$, $3$, and $3$. Hence $z^7-1$ does not have a divisor of degree $2$, and a binary cyclic code of length $7$ and dimension $2$ does not exist. A proof of the conjecture would supply the vectors for every prime $k$. Realizability would then be the only remaining requirement. Lemmas~\ref{lem:global} and~\ref{lem:table} give class assignments even when some class vectors are not realizable.

\section*{Acknowledgment}
The research of the first author was supported by SUTD Grant SKI 2021\_07\_04.

\end{document}